\documentclass[11pt,reqno]{amsart}
\usepackage[T1]{fontenc}
\usepackage{lmodern}
\usepackage{amsmath,amssymb,amsthm,mathtools}
\usepackage{microtype}
\usepackage[hidelinks]{hyperref}
\hypersetup{pdftitle={Geometric deformations and finite group actions on positively curved five-manifolds},pdfauthor={Sadeeb Simon Ottenburger}}
\allowdisplaybreaks[2]
\numberwithin{equation}{section}
\newtheorem{theorem}{Theorem}[section]
\newtheorem{proposition}[theorem]{Proposition}
\newtheorem{lemma}[theorem]{Lemma}
\newtheorem{corollary}[theorem]{Corollary}
\theoremstyle{definition}

\theoremstyle{remark}
\newtheorem{remark}[theorem]{Remark}
\newcommand{\R}{\mathbb R}
\newcommand{\Z}{\mathbb Z}

\newcommand{\Sp}{\operatorname{Sp}}
\newcommand{\Dic}{\operatorname{Dic}}
\newcommand{\Pin}{\operatorname{Pin}}

\newcommand{\secg}{\operatorname{sec}}
\newcommand{\vol}{\operatorname{vol}}
\newcommand{\im}{\operatorname{Im}}
\newcommand{\re}{\operatorname{Re}}
\newcommand{\av}[1]{\left\langle #1\right\rangle}
\newcommand{\N}{\mathcal N}
\newcommand{\cL}{\mathcal L}
\newcommand{\cP}{\mathcal P}
\newcommand{\dGH}{d_{\mathrm{GH}}}

\newcommand{\FR}{\cite{fang-rong}}
\newcommand{\Opre}{\cite{ottenburger-deformations}}
\title[Geometric deformations and finite group actions]{Geometric deformations and finite group actions on positively curved five-manifolds}
\author{Sadeeb Simon Ottenburger}
\address{Karlsruhe Institute of Technology, Karlsruhe, Germany}
\email{ottenburger@kit.edu}
\newcommand{\Cyc}{\mathrm C}
\newcommand{\Dih}{\mathrm D}
\newcommand{\Ne}{\mathcal N_{\mathrm{eff}}}
\date{}
\begin{document}
\begin{abstract}
We investigate the symmetries of a geometric deformation method developed in an earlier work for principal circle bundles $L^{a,b}$ over $S^2\times S^2$. For arbitrary nonzero Chern coefficients $a,b$, the construction preserves the normalizer of a circle in the diagonal $\Sp(1)$-action. We characterize the finite subgroups of the effective normalizer that act freely, and determine the fundamental groups and integral homology groups of the corresponding quotients. The classification includes cyclic, binary dihedral and, when the diagonal action has a nontrivial kernel, ordinary dihedral actions. Under the positivity assertion of the earlier deformation theorem, all these quotients of a fixed bundle admit metrics with a common strictly positive lower curvature bound and upper bound one. For the Chern coefficients admitting noncyclic normalizer quotients, there are infinite families with identical integral homology groups, universal cover $S^2\times S^3$ and unbounded indices of the centers of their fundamental groups. These families collapse to a four-dimensional orbit space. The positivity assertion for these deformations is therefore incompatible with Theorem A of Fang and Rong (2009).
\end{abstract}
\maketitle

\section{Introduction and main results}

Let $L^{a,b}$ be the total space of the principal $S^1$-bundle over $S^2\times S^2$ given by the first Chern class $ax+by$, where $x,y$ denote the generators induced by the two factors. The topology of these manifolds and of the associated open manifolds was studied in \cite{ottenburger-ajm,ottenburger-annalen}. In \Opre\ we developed a geometric deformation method for the construction of metrics of positive sectional curvature on the prescribed bundles with $ab\ne0$. In that work the variation of the Chern class led to families of different homeomorphism types within a fixed homotopy type. Here we study the symmetries of the deformations and the topology of the quotients by finite groups.

The deformation starts with a Cheeger quotient metric and uses two symmetric tensors obtained from phase-dependent boundary data by Codazzi interpolation and a second-order curvature correction. The polynomial lifts of these data involve spherical harmonics of even degree. We show that these lifts give invariance under the normalizer of a circle in the diagonal $\Sp(1)$-action, for all Chern coefficients in the construction. In particular, we need not impose a new symmetry condition on the analytic interpolation for each finite group. The resulting classification concerns a prescribed action on each bundle, not arbitrary smooth actions on its total space.

Throughout, $P=L^{a,b}$ with $ab\ne0$, $G=\Sp(1)$ is the group of unit quaternions, and
\[
 T_j=\{\exp(j\vartheta):\vartheta\in\R\},\qquad
 \N=N_G(T_j)=T_j\cup iT_j.
\]
Write $\Cyc_m$ for the cyclic group of order $m$, $\Dic_n$ for the binary dihedral group of order $4n$, and $\Dih_n$ for the ordinary dihedral group of order $2n$ ($n\geq2$, including $\Dih_2\cong\Cyc_2\times\Cyc_2$). We distinguish the diagonal action from its effective action. Set
\begin{equation}\label{eq:weights}
 r=\gcd(|a|,|b|),\qquad e=\begin{cases}1,&a+b\text{ odd},\\2,&a+b\text{ even},\end{cases}
 \qquad w_\pm=\frac{a\pm b}{e}.
\end{equation}
Let $K_e$ be the central subgroup of $G$ of order $e$. The action on $P$ has kernel $K_e$ (Section~\ref{sec:action}), and $\Ne=\N/K_e$ acts effectively. The effective normalizer is $\Pin(2)$ when $e=1$ and is isomorphic to $O(2)$ when $e=2$.

For fixed Cheeger parameter $t>0$ the deformation of \Opre\ has the form
\begin{equation}\label{eq:deform}
 g_s=g_0+sH+s^2\epsilon^{-2}Q,
\end{equation}
where $\epsilon$ is the fiber parameter. The tensors are constructed before choosing $\epsilon$. Our first result concerns these tensors, including their extensions across the inverse images of the diagonal and antidiagonal of the base.

\begin{theorem}\label{thm:symmetry}
For all integers $a,b$ with $ab\ne0$, the tensors of the construction in \cite[Sections~5--7]{ottenburger-deformations} can be chosen to be invariant under $\N$, with the prescribed longitudinal data unchanged. For the explicit ambient extensions of that construction with common radial cutoffs, one has
\begin{equation}\label{eq:inv-main}
 \Phi_v^*g_0=g_0,\qquad \Phi_v^*H=H,\qquad \Phi_v^*Q=Q
 \quad(v\in\N).
\end{equation}
In particular the deformed metrics \eqref{eq:deform} are invariant under the effective normalizer whenever they are positive definite.
\end{theorem}

We next give the consequences for finite quotients. The convention $\gcd(m,0)=m$ is used in the freeness conditions.

\begin{theorem}\label{thm:reduction}
Let $\Lambda$ be a finite subgroup of $\Ne$ of order $m$. Its action on $P$ is free if and only if
\begin{equation}\label{eq:admissible}
 \gcd(m,|w_+|)=\gcd(m,|w_-|)=1.
\end{equation}
For every such subgroup let $M_{\Lambda}=P/\Lambda$ and $\Pi_\Lambda=\pi_1(M_\Lambda)$. The following assertions hold.
\begin{enumerate}
\item The universal cover of $M_\Lambda$ is diffeomorphic to $S^2\times S^3$, and $\pi_2(M_\Lambda)\cong\Z$. The manifold is orientable. Its fundamental group is given by
\begin{equation}\label{eq:pi1-main}
\Pi_\Lambda\cong
\begin{cases}
 \Cyc_{rm},&\Lambda\cong\Cyc_m,\\
 \Cyc_r\times\Dic_n,&e=1,\ \Lambda\cong\Dic_n,\\
 \Cyc_{r/2}\times\Dic_n,&e=2,\ \Lambda\cong\Dih_n.
\end{cases}
\end{equation}
The last case can occur only when $a,b$ are even and $a/2,b/2$ have different parity. In particular $r/2$ is an odd integer in this case.
\item Put $A_\Lambda=(\Pi_\Lambda)_{\mathrm{ab}}$. The integral homology groups are
\begin{equation}\label{eq:homology-main}
 H_j(M_\Lambda;\Z)\cong
 \begin{cases}
 \Z,&j=0,2,5,\\
 A_\Lambda,&j=1,\\
 \Z\oplus A_\Lambda,&j=3,\\
 0,&j=4\text{ or }j>5.
 \end{cases}
\end{equation}
For $\Dic_n$ the abelianization is $(\Z/2)^2$ if $n$ is even and $\Z/4$ if $n$ is odd.
\item Suppose that $P$ admits an $\N$-invariant metric of strictly positive sectional curvature. There is one rescaling of this metric such that its quotients by all subgroups satisfying \eqref{eq:admissible} have metrics $g_\Lambda$ with
\begin{equation}\label{eq:pinched-main}
 0<\delta_{a,b}\leq\secg_{g_\Lambda}\leq1,
\end{equation}
where $\delta_{a,b}$ is independent of $\Lambda$.
\end{enumerate}
\end{theorem}

The finite subgroups of $\Ne$ are, up to isomorphism, cyclic or binary dihedral when $e=1$, and cyclic or ordinary dihedral when $e=2$. The criterion \eqref{eq:admissible} applies to every embedded subgroup. Thus Theorem~\ref{thm:reduction} covers the free finite actions arising from the effective normalizer. For example, the bundle $L^{1,2}$ has $e=r=1$ and $w_+=3,w_-=-1$. Its binary dihedral actions are free exactly when $3\nmid n$.

\begin{corollary}\label{cor:family}
Suppose that $w_+$ and $w_-$ are odd. For every $n\geq2$ with $\gcd(n,|w_+w_-|)=1$, let $M_n=P/\Lambda_n$, where $\Lambda_n$ is the image in $\Ne$ of
\[
 \Gamma_n=\langle \exp(j\pi/n),i\rangle\cong\Dic_n.
\]
Put $R=r/e$, which is an odd integer under these hypotheses. Then
\begin{equation}\label{eq:family-main}
 \pi_1(M_n)\cong\Cyc_R\times\Dic_n,\qquad
 [\pi_1(M_n):Z(\pi_1(M_n))]=2n.
\end{equation}
In particular the sequence $n=2^k$, $k\geq1$, consists of pairwise non-homotopy equivalent manifolds with identical integral homology groups and nontrivial second homotopy group. If the metric hypothesis of Theorem~\ref{thm:reduction}(3) holds, these metrics have a common strictly positive pinching constant. Moreover
\[
 \vol(M_n,g_n)=O(n^{-1}),\qquad
 \dGH((M_n,g_n),P/\N)=O(n^{-1}),
\]
where the orbit space has the quotient distance of the rescaled metric and dimension four.
\end{corollary}

The hypotheses on the weights in Corollary~\ref{cor:family} describe exactly those bundles admitting noncyclic finite free actions of the effective normalizer. They hold when $a,b$ have different parity, or when they are both even and $a/2,b/2$ have different parity.

Theorem A of Fang and Rong \FR\ asserts that for every $\delta>0$ there is a constant $w(\delta)$ such that a closed five-manifold with $\delta\leq\secg M\leq1$ is homeomorphic to a spherical space form if the index of the center of its fundamental group is at least $w(\delta)$. The proof uses local isometric torus actions on collapsed manifolds; see also \cite{cfg,rong-collapse}. Our results give the following conditional consequence.

\begin{corollary}\label{cor:conditional}
Assume the intrinsic positivity assertion of \cite[Theorem~8.4]{ottenburger-deformations} for the invariant deformation of Theorem~\ref{thm:symmetry} on a bundle for which both weights $w_\pm$ are odd. Then the manifolds in Corollary~\ref{cor:family} with $n=2^k$ give counterexamples to the spherical space form assertion of \cite[Theorem~A]{fang-rong}.
\end{corollary}

The positivity assertion is a substantive input, not a consequence of the group action or the formal checks described at the end of the paper. We keep it explicit since the conclusion conflicts with an existing theorem. Section~\ref{sec:positivity} describes the intrinsic curvature estimates on which this input depends. The incompatibility alone does not determine which assertion fails. In Section~\ref{sec:holonomy} we examine the local circle action and the distinction between centrality in the holonomy kernel and centrality in the full fundamental group. The orbit and group calculations there do not require a curvature assumption.

\section{The action on the circle bundle}\label{sec:action}

We use the associated-bundle description of $L^{a,b}$. Write $I(v)=\exp(iv)$ and $J(v)=\exp(jv)$ for the two circle subgroups of $G$. On $G\times G\times S^1$ consider the free right torus action
\begin{equation}\label{eq:torus}
 (q_1,q_2,z)\cdot(\alpha,\beta)
 =(q_1I(\alpha),q_2I(\beta),e^{-i(a\alpha+b\beta)}z),
\end{equation}
where $\alpha,\beta$ are taken modulo $2\pi$. In the notation of \Opre, the quotient is $L^{a,b}$ and the projection $\pi$ to the base is given by
\[
 [q_1,q_2,z]\longmapsto(p,q)=(-q_1iq_1^{-1},-q_2iq_2^{-1}).
\]
We keep the Chern class convention of \Opre. Freeness of the torus action follows from the first two components of \eqref{eq:torus}. Since the torus is compact, the quotient is a smooth closed manifold. The residual phase multiplication is the principal circle action.

For $v\in G$ define
\begin{equation}\label{eq:action}
 \Phi_v[q_1,q_2,z]=[vq_1,vq_2,z].
\end{equation}
Left multiplication commutes with \eqref{eq:torus}; hence \eqref{eq:action} defines a smooth action. The induced action on the base is the diagonal rotation $R_v(p,q)=(vpv^{-1},vqv^{-1})$. When acting on one imaginary quaternion we also use the notation $R_v$.

\begin{lemma}\label{lem:cover}
Put $a_0=a/r$ and $b_0=b/r$. The manifold $P_0=L^{a_0,b_0}$ is simply connected and diffeomorphic to $S^2\times S^3$. The map
\begin{equation}\label{eq:power-cover}
 f_r:P_0\longrightarrow P,\qquad [q_1,q_2,z]\longmapsto[q_1,q_2,z^r],
\end{equation}
is the universal covering, with deck group $\mu_r\cong\Cyc_r$ acting by multiplication on the phase. It is $G$-equivariant.
\end{lemma}
\begin{proof}
The homotopy sequence of the principal circle bundle gives $\pi_1(L^{a,b})\cong\Z/r$, since the boundary map is evaluation of $ax+by$ on the two generators of $\pi_2(S^2\times S^2)$. In particular $P_0$ is simply connected. The rank of $H^2(P_0;\Z)$ is one by the Gysin sequence, and $TP_0\cong\pi^*T(S^2\times S^2)\oplus\R$ gives $w_2(P_0)=0$. The classification of primitive circle bundles over simply connected four-manifolds gives $P_0\cong S^2\times S^3$ (\cite{duan-liang}; see also \cite[Lemma~2.2]{ottenburger-deformations}). Equation \eqref{eq:torus} with the primitive coefficients shows that \eqref{eq:power-cover} respects the equivalence relation. In local bundle trivializations (cf. \cite{husemoller}) it is the identity on the base and the $r$th-power map on the circle. Its deck transformations are the $r$th roots of unity acting on the phase. Equation \eqref{eq:action} gives equivariance, and the deck transformations commute with the $G$-action.
\end{proof}

\begin{lemma}\label{lem:kernel}
The kernel of \eqref{eq:action} is $K_e$. The normalizer of $T_j$ is $T_j\cup iT_j$. Its finite subgroups are cyclic or binary dihedral; the finite subgroups of $\N/\{1,-1\}\cong O(2)$ are cyclic or ordinary dihedral.
\end{lemma}
\begin{proof}
A kernel element acts trivially on the base and hence is central in $G$. On the total space $\Phi_{-1}$ equals phase multiplication by $(-1)^{a+b}$, by \eqref{eq:torus}. This gives $K_e$. Conjugation on the imaginary quaternions shows that the normalizer preserves the line $\R j$. The centralizer of $j$ is $T_j$, and $iji^{-1}=-j$. This gives the two components of $\N$. Every element of $iT_j$ squares to $-1$ and inverts $T_j$ by conjugation. A finite subgroup not contained in $T_j$ meets $T_j$ in a cyclic subgroup containing $-1$, of index two. If the intersection has order $2n$, the subgroup is binary dihedral for $n\geq2$, by the relations in Lemma~\ref{lem:group}; for $n=1$ it is cyclic of order four. A generator outside $T_j$ can be conjugated to $i$ by a rotation in $T_j$. The quotient by $\{1,-1\}$ acts faithfully as the subgroup of $SO(3)$ preserving $\R j$, identified with $O(2)$ by restriction to its orthogonal plane. An element in the second component of this quotient is a reflection. The cyclic intersection and inversion relation give the stated classification in $O(2)$, with the order-two reflection group included among the cyclic groups.
\end{proof}

\begin{lemma}\label{lem:group}
For $n\geq2$ the group $\Gamma_n$ has order $4n$, center $\{1,-1\}$, and abelianization $(\Z/2)^2$ for even $n$ and $\Z/4$ for odd $n$.
\end{lemma}
\begin{proof}
Put $A=J(\pi/n)$ and $B=i$. Quaternion multiplication gives
\begin{equation}\label{eq:dic}
 A^{2n}=1,\qquad B^2=A^n=-1,\qquad BAB^{-1}=A^{-1}.
\end{equation}
The elements $A^j$ and $BA^j$, $0\leq j<2n$, are distinct and form a group by \eqref{eq:dic}. The relations reduce every word to one of these forms, so they give a presentation. Among the powers of $A$ only $1,A^n$ commute with $B$. No element in the second component commutes with $A$, since $A\ne A^{-1}$. The commutator subgroup is $\langle A^2\rangle$, as $[B,A]=A^{-2}$ and the quotient by this subgroup is abelian. In the abelianization $A^2=1$ and $B^2=A^n$. For even $n$ these are two independent generators of order two; for odd $n$, $A=B^2$ and the group is cyclic of order four. In either case the quotient has order four.
\end{proof}

\begin{lemma}\label{lem:stabilizers}
For the diagonal action of $G$ on $P$, an element of finite order $d$ has a fixed point if and only if $d$ divides $a+b$ or $a-b$. For the effective action of $G/K_e$, an element of finite order $d$ has a fixed point if and only if $d$ divides $w_+$ or $w_-$.
\end{lemma}
\begin{proof}
By \eqref{eq:torus}, $v\in G$ fixes $[q_1,q_2,z]$ if and only if there are angles $\alpha,\beta$ with
\begin{equation}\label{eq:fixed}
 q_1^{-1}vq_1=I(\alpha),\quad
 q_2^{-1}vq_2=I(\beta),\quad e^{i(a\alpha+b\beta)}=1.
\end{equation}
Every unit quaternion is conjugate to $I(\vartheta)$. Its conjugacy class meets $T_i$ precisely in $I(\vartheta)$ and $I(-\vartheta)$, with the two possibilities coinciding for central elements. Since the choices of $q_1,q_2$ are independent, \eqref{eq:fixed} has a solution if and only if
\begin{equation}\label{eq:phase-test}
 e^{i(a+b)\vartheta}=1\quad\text{or}\quad e^{i(a-b)\vartheta}=1.
\end{equation}
If $v$ has order $d$, the parameter $\vartheta$ is $2\pi j/d$ modulo $2\pi$, for $j$ prime to $d$. This proves the first assertion. When $e=2$, the order of the class of $v$ in $G/K_e$ is the least positive $d$ with $v^d\in\{1,-1\}$. Thus $\vartheta=\pi j/d$ modulo $\pi$ with $\gcd(j,d)=1$. Both $a+b$ and $a-b$ are even, so the criterion \eqref{eq:phase-test} is independent of the lift and is equivalent to the divisibility of a half-weight by $d$.
\end{proof}

\begin{proof}[Proof of the freeness criterion in Theorem~\ref{thm:reduction}]
By Lagrange's theorem the order of every element divides $m$. If both gcd conditions hold, Lemma~\ref{lem:stabilizers} excludes fixed points for every nonidentity element. Conversely if a prime $p$ divides $m$ and either weight, Cauchy's theorem supplies an element of order $p$ with a fixed point. This proves \eqref{eq:admissible}. In particular the proof applies to every finite subgroup of $G/K_e$, whether or not it lies in $\Ne$. The same argument for a finite subgroup $\Gamma\subset G$ of the original diagonal action gives the criterion $\gcd(|\Gamma|,|a+b|)=\gcd(|\Gamma|,|a-b|)=1$. The normalizer restriction concerns the isometry of the action.

For the noncyclic subgroups in Lemma~\ref{lem:kernel}, the condition is $\gcd(2n,|w_+|)=\gcd(2n,|w_-|)=1$, as $2n$ and $4n$ have the same prime divisors. Equivalently both weights must be odd and $n$ relatively prime to their product. In the case $e=2$ their oddness means $a+b\equiv a-b\equiv2\pmod4$. Consequently $a,b$ are even, with $a/2,b/2$ of different parity, and $r/2$ is odd. This also proves the stated characterization of the bundles in Corollary~\ref{cor:family}.
\end{proof}

For use below, we record the isotropy of the effective circle $T_j/K_e$. At a point whose base coordinates are not both poles of the rotation about $j$, the stabilizer in $T_j$ is contained in $\{1,-1\}$, and is exactly $K_e$. At $(s_1j,s_2j)$, $s_1,s_2\in\{1,-1\}$, equation \eqref{eq:fixed} becomes
\begin{equation}\label{eq:pole}
 e^{-i(s_1a+s_2b)\vartheta}=1.
\end{equation}
Hence the effective circle stabilizers at these poles have orders $|w_+|$ and $|w_-|$, according to whether the signs agree or differ. A zero weight denotes the whole circle stabilizer. In particular if both weights are odd the action has only finite stabilizers and has trivial principal stabilizer.

\section{The deformation tensors and their symmetry}\label{sec:invariance}

We show that the normalizer symmetry is present in the explicit tensors, not merely in their restrictions to the zero planes. For the notation of the deformation we refer to \cite[Sections~3--7]{ottenburger-deformations}. We recall the formulas needed here.

\subsection{The background metric and the harmonic lifts}
Equip $G$ with the bi-invariant round metric of radius two and the phase circle with length $2\pi r_0$. The metric on $P$ induced by the product metric through \eqref{eq:torus} is $G$-invariant. Its Cheeger deformation with parameter $t>0$ with respect to \eqref{eq:action} is also $G$-invariant, since the auxiliary group metric is bi-invariant; see \cite{cheeger,mueter,ziller}. This gives the first equality of \eqref{eq:inv-main} for $g_0$. Write
\[
 h=\frac{2}{\sqrt{1+2t}},\qquad R_c=\frac{\pi}{2h}.
\]
The longitudinal cylinder maps are
\begin{equation}\label{eq:cylinder}
 c_{u,z}(x,\rho)=
 [uJ(x-h\rho/2),uJ(x+h\rho/2),z],
 \quad 0\leq\rho\leq R_c,\quad x\in\R/2\pi\Z.
\end{equation}
The boundary lies over $\Delta_+=\{(p,p)\}$ and $\Delta_-=\{(p,-p)\}$. On these two spheres the Chern numbers are $a+b$ and $a-b$. No coprimality or parity condition is imposed on these two Chern numbers in the construction of the lifts.

The lifts used in \cite[Lemma~5.3 and Theorem~5.4]{ottenburger-deformations} are finite linear combinations of functions of the form
\begin{equation}\label{eq:lift}
 U_\ell(u)=\frac{Y_\ell(u^{-1}ju)}{Y_\ell(j)},
\end{equation}
where $Y_\ell$ is a spherical harmonic of even degree $\ell$ with nonzero value at $j$. The specified right circle weight determines the azimuthal weight of $Y_\ell$ about $i$. The even degrees arise from the Legendre expansion of even polynomials; see \cite{atkinson-han} for the spherical harmonic terminology. For $\sigma=0,1$ and $d=4,8$ denote the four lifts by $U_{\sigma,d}$. If $c_0=a+b$ and $c_1=a-b$, their right character is
\[
 U_{\sigma,d}(uI(v))=e^{idc_\sigma v}U_{\sigma,d}(u).
\]
The boundary primitives are $d^{-1}\im(z^dU_{\sigma,d}(u))$, and their phase derivatives are $\re(z^dU_{\sigma,d}(u))$.

\begin{lemma}\label{lem:lifts}
For $v\in\N$, all four lifts satisfy $U_{\sigma,d}(vu)=U_{\sigma,d}(u)$. The full boundary functions on the cylinder with parameter $(vu,z)$ are equal to those on the cylinder with parameter $(u,z)$.
\end{lemma}
\begin{proof}
For $v\in\N$ one has $v^{-1}jv=\pm j$. The restriction of a homogeneous polynomial of even degree to the sphere is an even function. Consequently
\[
 Y_\ell((vu)^{-1}j(vu))=Y_\ell(u^{-1}ju).
\]
This proves the assertion first for \eqref{eq:lift} and then for the four finite sums. The functions at the two ends are evaluated at $uJ(x)$ and $uJ(x-\pi/4)$, respectively, with the same phase $z$. Replacing $u$ by $vu$ leaves these evaluations unchanged for every $x$ and $z$. Moreover,
\begin{equation}\label{eq:cylinder-equiv}
 \Phi_v\circ c_{u,z}=c_{vu,z},
\end{equation}
with the coordinates $x,\rho$ unchanged.
\end{proof}

\subsection{The interpolation on the cylinder}
The first weight gives a pair of boundary functions $f_0,f_1$ with a common angular mean $F$; the second gives $g_0^{\partial},g_1^{\partial}$ with common mean $G^{\partial}$. We write $g_i^{\partial}$ to distinguish these scalar functions from the background metric. The interpolation uses the unique mean-zero periodic primitive $J_0$ of a mean-zero function on $\R/2\pi\Z$. With $e_0=0,e_1=R_c$ and fixed radial cutoffs $\chi_i$, its potential is
\begin{multline}\label{eq:potential}
 \mathcal U(x,\rho)=\sum_{i=0}^1\chi_i(\rho)\bigg\{
 J_0^2(f_i-F)(x) +(\rho-e_i)J_0(g_i^{\partial}-G^{\partial})(x)\\
 -\frac{(\rho-e_i)^2}{2}(f_i(x)-F)\bigg\}.
\end{multline}
Here one may include the fixed multiplier of the second weight in $g_i^{\partial}$ and $G^{\partial}$. The tensor $S$ is the sum of the Hessian of $\mathcal U$ and the matrix with constant first row $(F,G^{\partial})$ and radial second diagonal entry. The latter is also prescribed by the common means and fixed radial data. The construction of the second tensor involves a radial correction $D$ and the two moments, with weights $\rho$ and $R_c-\rho$, of the angular mean of
\[
 -\frac14\det(\partial_\phi S)+D.
\]
As in \cite[Theorem~6.5]{ottenburger-deformations}, use a common pair of radial test functions for the correction. The coefficients of the positive target are determined by a fixed invertible two-by-two moment matrix. If $W$ is the target minus the input, the cylinder correction has entries
\begin{equation}\label{eq:correction}
 \begin{split}
 (Q_C)_{11}&=-2\int_0^\rho(\rho-r)\av{W}(r)\,dr,\\
 (Q_C)_{22}&=-2J_0^2(W-\av W),\qquad (Q_C)_{12}=0.
 \end{split}
\end{equation}
It vanishes on common end collars.

\begin{lemma}\label{lem:interpolation}
The coefficient functions of $S$ and $Q_C$ are unchanged when $(u,z)$ is replaced by $(vu,z)$, for $v\in\N$.
\end{lemma}
\begin{proof}
By Lemma~\ref{lem:lifts}, the input functions are identical, including their dependence on the phase. This equality is preserved by angular means, periodic primitives, partial derivatives, products and multiplication by the fixed radial functions. Thus \eqref{eq:potential} and the tensor $S$ have the asserted property. The moments defining the target for the second correction are unchanged. The fixed moment matrix gives the same target, and then \eqref{eq:correction} gives the same tensor $Q_C$.
\end{proof}

\subsection{The regular part of the total space}
At a point $(p,q)$ with $p\ne\pm q$ put
\[
 m=\frac{p+q}{|p+q|},\qquad N=\frac{p\times q}{|p\times q|},
 \qquad \rho=\frac{\arccos\langle p,q\rangle}{2h}.
\]
Choose a unit quaternion $u$ sending $(-i,j)$ to $(m,N)$ by conjugation. There are two choices, differing by the central sign. With the convention of \eqref{eq:cylinder}, the fiber phase $z$ is determined once $u$ is chosen. The two choices give the same coefficient functions because the weights $4,8$ are even and the lifts are invariant under $u\mapsto-u$.

For $X=(X_1,X_2)\in T_{(p,q)}(S^2\times S^2)$ put
\begin{align*}
 \lambda_x(X)&=\tfrac14\big(\langle N\times p,X_1\rangle+
                                      \langle N\times q,X_2\rangle\big),\\
 \lambda_\rho(X)&=\tfrac1{2h}\big(\langle N\times q,X_2\rangle-
                                      \langle N\times p,X_1\rangle\big).
\end{align*}
They are the dual coordinate functionals on the longitudinal pair $(2N\times p,2N\times q),(-hN\times p,hN\times q)$. By evaluating their arguments through $d\pi$, define the tensor
\begin{multline}\label{eq:regular}
 H_{\rm reg}(X,Y)=S_{11}\lambda_x(X)\lambda_x(Y)+S_{22}\lambda_\rho(X)\lambda_\rho(Y)\\
 +S_{12}\big(\lambda_x(X)\lambda_\rho(Y)+\lambda_\rho(X)\lambda_x(Y)\big),
\end{multline}
where the coefficients are evaluated at $(0,\rho)$ with parameter $(u,z)$. Define $Q_{\rm reg}$ in the same manner from $Q_C$.

The rotations $R_v$ preserve the inner product and cross product. Thus they transform $m,N$ to $R_vm,R_vN$ and leave $\rho$ unchanged. The adapted representative at the transformed point can be chosen with $vu$ in place of $u$ and the same phase. Lemma~\ref{lem:interpolation} and the covariance of the two functionals prove
\[
 \Phi_v^*H_{\rm reg}=H_{\rm reg},\qquad
 \Phi_v^*Q_{\rm reg}=Q_{\rm reg}.
\]
These are equalities of bilinear forms on the entire tangent space. Since $Q_C$ vanishes near the ends, $Q_{\rm reg}$ extends by zero to the whole total space. The additional correction is the pullback of a tensor on the base. In the notation of \cite[Equation~(7.5)]{ottenburger-deformations}, it is
\begin{equation}\label{eq:basic}
 Q_{\rm basic}(X,Y)=-\frac{\kappa}{16w^2}
 P_6(1-\langle p,q\rangle^2)\langle \beta(X),\beta(Y)\rangle,
\end{equation}
where $w=2h$, $\kappa>0$, $\beta(X)=p\times X_1+q\times X_2$ and $P_6$ is the radial polynomial in that construction. Every expression in \eqref{eq:basic} is invariant under simultaneous rotations, so $Q_{\rm basic}$ is $G$-invariant. We conclude that $Q=Q_{\rm reg}+Q_{\rm basic}$ is $\N$-invariant everywhere.

\subsection{The extension across the two end strata}
We next verify the full tensor near the diagonal and antidiagonal. It is not sufficient to use only \eqref{eq:cylinder-equiv}, since several longitudinal planes occur at a point over either stratum.

Let $\sigma=1$ or $-1$ and work where $\langle p,\sigma q\rangle>\cos(\pi/6)$. Write $q'=\sigma q$ and set
\begin{equation}\label{eq:collar-vectors}
 \begin{split}
 m&=\frac{p+q'}{|p+q'|},\qquad v_0=\frac{q'-p}{|p+q'|},\\
 \xi&=\frac1h\left(\int_0^1\frac{d\lambda}{1+\lambda^2|v_0|^2}\right)m\times v_0 .
 \end{split}
\end{equation}
All these functions are smooth on the collar. On a regular cylinder $\xi=(\rho-e)N$, with $e=0$ or $R_c$. In particular no choice of the normal $N$ is needed at the singular stratum.

For nonantipodal unit imaginary quaternions $x,y$, the unit quaternion
\[
 r(x,y)=\frac{1-yx}{\sqrt{2(1+\langle x,y\rangle)}}
\]
sends $x$ to $y$ by conjugation. The collar map to the end sphere is obtained by replacing $q_1,q_2$ by $r(p,m)q_1,r(q,\sigma m)q_2$ and leaving the phase unchanged. This map respects the equivalence relation \eqref{eq:torus}. For any $v\in G$,
\begin{equation}\label{eq:rot-equiv}
 r(R_vx,R_vy)=vr(x,y)v^{-1}.
\end{equation}
It follows that the collar map commutes with \eqref{eq:action}.

Choose end representatives of the form $(q_c,q_c,z_c)$ at the first end and $(q_c,q_cJ(\pi/2),z_c)$ at the second. Changing $q_c$ to $q_cI(\alpha)$ changes $z_c$ by the inverse character of weight $c_0$ or $c_1$, respectively. Thus the boundary primitives are independent of this choice. Write
\[
 \begin{aligned}
 C(\lambda)&=\frac{1+\lambda\xi}{\sqrt{1+\lambda^2|\xi|^2}},\\
 f(\lambda)&=\tfrac14\im(z_c^4U_{i,4}(C(\lambda)q_c)),\\
 g(\lambda)&=\tfrac18\im(z_c^8U_{i,8}(C(\lambda)q_c)),
 \end{aligned}
\]
where $i=0,1$ denotes the two ends in the subscripts of $U$. The scalar coefficients of the extension in \cite[Equation~(7.7)]{ottenburger-deformations} are
\begin{equation}\label{eq:collar-coeff}
 c_{11}=f(0)+Tg'(0)-\tfrac12 f''(0),\quad
 c_{12}=Tg(0)-f'(0),\quad c_{22}=-f(0),
\end{equation}
with the common multiplier $T$ of the second weight. Here the derivatives are in the auxiliary real parameter $\lambda$.

Under $\Phi_v$, $\xi$ transforms to $R_v\xi$ by \eqref{eq:collar-vectors}. By \eqref{eq:rot-equiv} we may use the end representatives with $vq_c$ instead of $q_c$ and unchanged $z_c$. The auxiliary path is then $vC(\lambda)v^{-1}$, so the argument of each harmonic lift is $vC(\lambda)q_c$. For $v\in\N$ Lemma~\ref{lem:lifts} gives the same functions $f,g$ on an interval in $\lambda$. Their derivatives in \eqref{eq:collar-coeff} are therefore unchanged.

For a nonzero vector $d$ let $\mathcal R_d$ be orthogonal reflection in $d^\perp$. Define the transported vectors
\[
 \begin{aligned}
 X'_1&=\mathcal R_{p+m}X_1,& X'_2&=\mathcal R_{q'+m}(\sigma X_2),\\
 S_0(X)&=\tfrac14(X'_1+X'_2),& T_0(X)&=\tfrac1{2h}(X'_2-X'_1).
 \end{aligned}
\]
They lie in $T_mS^2$. Both denominators in the reflection formulas are bounded away from zero on the collar. The ambient tensor is
\begin{multline}\label{eq:ambient}
 H_\sigma(X,Y)=c_{11}\langle S_0(X),S_0(Y)\rangle
 +c_{22}\langle T_0(X),T_0(Y)\rangle\\
 +c_{12}\big(\langle S_0(X),T_0(Y)\rangle+
                 \langle T_0(X),S_0(Y)\rangle\big).
\end{multline}
On the longitudinal pair, reflection sends $N\times p$ and $N\times q'$ to $N\times m$, so that $S_0(\partial_x)=T_0(\partial_\rho)=N\times m$ and the two other evaluations vanish. The derivatives in \eqref{eq:collar-coeff} reproduce the collar coefficients because $C(\lambda)q_c=q_cJ(\arctan(\lambda(\rho-e)))$ along the cylinder. This gives the required longitudinal restriction, and smoothness extends the identities to the end. For an orthogonal map $R$ one has $\mathcal R_{Rd}R=R\mathcal R_d$. This proves that $S_0,T_0$ transform under $\Phi_v$ by the same rotation $R_v$. Together with the invariance of the coefficients, \eqref{eq:ambient} gives $\Phi_v^*H_\sigma=H_\sigma$ for $v\in\N$ on the whole collar, including its end sphere. The result is independent of the choice of phase representative.

Finally $H$ is obtained from $H_{\rm reg},H_+,H_-$ with cutoffs that depend only on $\langle p,q\rangle$. These cutoffs are invariant. All forms used in the construction vanish when an argument is vertical for $\pi$, and the action \eqref{eq:action} preserves this vertical bundle. Thus the preceding equalities hold on $TP$, not merely after restricting to the longitudinal planes. This proves Theorem~\ref{thm:symmetry}. All choices here are made for fixed $a,b,t$ before the fiber parameter or a finite subgroup is chosen. In particular no uniform estimate as the Chern class varies is used.

\begin{remark}\label{rem:averaging}
There is also a way to obtain invariant tensors without requiring the specific formula \eqref{eq:ambient}. Suppose smooth tensors with the prescribed longitudinal restrictions exist. Average each tensor under the compact group $\N$ with respect to normalized Haar measure. Since the longitudinal data are invariant by Lemma~\ref{lem:interpolation} and \eqref{eq:cylinder-equiv}, their restrictions do not change under averaging. Smoothness, symmetry and vanishing on vertical arguments are preserved. In particular any differential identities involving only the longitudinal restrictions and the phase derivatives remain valid. This is an averaging of the deformation tensors, not an averaging of positively curved metrics; the latter would not in general preserve positive sectional curvature.
\end{remark}

\section{The intrinsic positivity input}\label{sec:positivity}

We describe the analytic condition needed to use the invariant tensors of Section~\ref{sec:invariance}. In particular the argument distinguishes strict positivity on the original zero planes from strict positivity on all tangent planes. The former does not by itself imply the latter. The following reduction uses the geometric estimates of \cite[Sections~3, 4 and 8]{ottenburger-deformations}; it makes explicit the order of the uniform choices. This section is not an independent verification of the full analytic construction in that reference.

\subsection{The local curvature expression}
On the longitudinal components of a symmetric tensor $F$, define
\[
 \cL(F)=-\tfrac12(\partial_\rho^2F_{11}+\partial_x^2F_{22}
                              -2\partial_x\partial_\rho F_{12}).
\]
The conditions furnished by \cite[Theorem~7.1]{ottenburger-deformations} are
\begin{equation}\label{eq:analytic-input}
 \partial_\rho H_{11}=\partial_xH_{12},\quad
 \partial_\rho H_{12}=\partial_xH_{22},\quad
 \cL(Q)-\tfrac14\det(\partial_\phi H)\geq\gamma>0
\end{equation}
for all cylinders and phases, including both ends, with $\gamma$ independent of $\epsilon$ for fixed $a,b,t$. The determinant in \eqref{eq:analytic-input} is a two-by-two determinant. These conditions refer to smooth ambient tensors, chosen before $\epsilon$; in particular one cannot prescribe unrelated two-dimensional tensors on intersecting cylinders. The harmonic lifts, equal boundary means, two affine moment estimates and global extensions in Sections~5--7 of the cited reference are the construction underlying this input.

For clarity we recall the intrinsic frame used to compare the curvature expressions. In adapted local Hopf sections the bundle coordinates are $(x,\rho,l_1,l_2,\phi)$, with representatives
\[
 q_i=uJ(s_i)\exp(-kl_i/2),\qquad
 s_1=x-h\rho/2,\quad s_2=x+h\rho/2,\quad z=e^{i\phi}.
\]
For $|l_i|<\pi/2$, the longitude and latitude coordinate vectors on the corresponding sphere are orthogonal with lengths $2\cos l_i$ and $1$. Thus these are genuine local coordinates, also at $\rho=0,R_c$, after restricting the angular variables to local intervals. They need not give a single injective chart on the full parameter set.

For $(p,q)$ in the base define $A\zeta=(\zeta\times p,\zeta\times q)$, $\mu=(ap+bq)/2$ and $B_t=(1+tA^*A)^{-1}$, using the product round metric for the adjoint. The Cheeger quotient has the bundle expression
\begin{equation}\label{eq:background}
 g_0=b_t+\ell\theta_t^2,\quad
 b_t=(1+tAA^*)^{-1},\quad
 \theta_t=\theta_0+t\langle AB_t\mu,\cdot\rangle,\quad
 \ell=(\epsilon^{-2}+\beta_t)^{-1},
\end{equation}
where $\beta_t=t\langle\mu,B_t\mu\rangle$ and $\theta_0$ is the product Hopf connection. The horizontal block denotes the corresponding bilinear form with respect to the product metric. Here $\epsilon^{-2}=r_0^{-2}+(a^2+b^2)/4$. These expressions follow by inverting the cometric of the Cheeger quotient (cf. \cite[Equation~(3.6)]{ottenburger-deformations}). The quantities $b_t,\theta_t,\beta_t$ do not depend on $\epsilon$, and $d\ell=-\ell^2d\beta_t$.

Write $y=(x,\rho,l_1,l_2)$ and $\theta_t=d\phi+\sum\theta_i\,dy_i$. Put $e_0=\partial_\phi$, $e_i=\partial_{y_i}-\theta_i\partial_\phi$ for $1\leq i\leq4$. The metric \eqref{eq:deform} is block diagonal in this frame, with horizontal block $B(s)=B(0)+sH+s^2\epsilon^{-2}Q$ and vertical entry $\ell$. The coefficients of $\theta_t$ do not depend on $\phi$. Hence $[e_i,e_j]=-\Omega_{ij}e_0$, $[e_i,e_0]=0$, with $\Omega_{ij}=\partial_i\theta_j-\partial_j\theta_i$. Let $C_{ijk}=g_s(\nabla_{e_i}e_j,e_k)$, and denote phase differentiation by a dot. The Koszul formula gives
\begin{align*}
 C_{ijk}&=\tfrac12(e_iB_{jk}+e_jB_{ik}-e_kB_{ij}),\\
 C_{ij0}&=-\tfrac12(\dot B_{ij}+\ell\Omega_{ij}),\qquad
 C_{i0j}=C_{0ij}=\tfrac12(\dot B_{ij}+\ell\Omega_{ij}),\\
 C_{i00}&=C_{0i0}=\tfrac12\partial_i\ell,\qquad
 C_{00i}=-\tfrac12\partial_i\ell,\quad C_{000}=0,
\end{align*}
where $i,j,k\geq1$ in the first two lines. With $[e_i,e_j]=\sum_m c^m_{ij}e_m$ and $R_{ijkl}=g_s(R^{g_s}(e_i,e_j)e_k,e_l)$, the curvature identity is
\begin{equation}\label{eq:curvature}
 \begin{split}
 R_{ijkl}={}&e_iC_{jkl}-e_jC_{ikl}-\sum_m c^m_{ij}C_{mkl}\\
 &+\sum_{m,n}g^{mn}(C_{ikm}C_{jln}-C_{jkm}C_{iln}).
 \end{split}
\end{equation}
This follows by differentiating the inner products defining $C$ and applying metric compatibility; cf. \cite{kobayashi-nomizu}. It is the curvature of the full metric, not of a metric induced on a cylinder.

Along $l_1=l_2=0$, the coefficients $\theta_1,\theta_2,\Omega_{12}$ vanish and the longitudinal coefficients of $b_t$ are constant. The product of the equators is totally geodesic for $b_t$: simultaneous reflection in their plane preserves $AA^*$ and the product metric, and the equators form a component of the fixed-point set. Consequently the background $C_{ijm}$ vanish there for $i,j\in\{1,2\}$ and every $m$. Inserting these equalities into \eqref{eq:curvature} and using the first two equations of \eqref{eq:analytic-input} gives
\begin{equation}\label{eq:second}
 R_{1221}(g_s)=s^2\left\{\epsilon^{-2}\cL(Q)+J(s)
                -\frac{\det(\dot H+s\epsilon^{-2}\dot Q)}{4\ell}\right\},
\end{equation}
where $J(s)$ consists of the horizontal products after division by $s^2$. Its value at $s=0$ depends on $B(0)$ and the first derivatives of $H$, not on $\epsilon$. Formula \eqref{eq:second} is the center calculation of \cite[Proposition~8.1]{ottenburger-deformations}. In view of \eqref{eq:background} and \eqref{eq:analytic-input}, the second-order coefficient is bounded below by $\gamma\epsilon^{-2}-M$, with a common $M$ on the compact family of centers.

\subsection{Estimates away from the zero planes}
For the next step it is necessary to control transverse planes, including the planes with a vertical component. We recall the two estimates that enter this argument. Denote the curvature numerator of a pair of represented tangent vectors by $\mathcal R_s(w)$. In the frame just described, store a vector by its four horizontal coordinates and its vertical momentum $m=\ell\theta_t(X)$, so that its vertical coordinate in the frame is $m/\ell$. The center pairs $w_0$ have zero latitudes and stored vectors
\[
 \begin{gathered}
 (c_L,-d_L,0,0,0),\qquad(c_L,d_L,0,0,0),\\
 c_L=L(1+2t)/4,\quad d_L=L/(2h),\quad 1\leq L\leq2.
 \end{gathered}
\]
In a comparison with $w_0$ the cylinder parameters and phase are kept fixed. Proposition~8.2 of \Opre\ supplies the estimate
\begin{equation}\label{eq:firstvariation}
 |\partial_s\mathcal R_s(w)|_{s=0}\leq C D+M_\epsilon D^2,
 \quad |w-w_0|\leq D\leq1,
\end{equation}
where $C$ is independent of $\epsilon$, but $M_\epsilon$ is allowed to depend on it. The independence of the leading constant is essential. In \eqref{eq:curvature}, for four horizontal indices the factor $\ell^{-1}$ in a differentiated vertical product cancels against the background factor $\ell$ in one of the two coefficients. At a center, with one vertical and three longitudinal indices, the derivative terms of $R'_{ijk0}/\ell$ vanish by the Codazzi identities for $\dot H$. In the remaining terms, cancellation of $\ell$ or the identity $\partial_i\ell/\ell^2=-\partial_i\beta_t$ gives bounded coefficients. Terms containing at least two deviation coordinates may instead be estimated for fixed $\epsilon$. This is the distinction between the two terms in \eqref{eq:firstvariation}.

For the second estimate, work with the horizontal lifts of the two vectors in the product quotient used to define $g_0$. In spatial angular coordinates $(U,V,Z,W)$ their horizontal conditions are
\begin{equation}\label{eq:horizontal}
 2\langle p,U\rangle=-ar_0^2Z,\qquad
 2\langle q,V\rangle=-br_0^2Z,\qquad W=-t(U+V).
\end{equation}
The projected base velocity is $((U-W)\times p,(V-W)\times q)$ and the stored momentum is $r_0^2Z$. The product curvature numerator of a pair is
\begin{equation}\label{eq:product}
 \cP=\tfrac14\left(|U_1\times U_2|^2+|V_1\times V_2|^2
                                   +t^{-1}|W_1\times W_2|^2\right).
\end{equation}
O'Neill's formula \cite{oneill} gives $\mathcal R_0\geq\cP\geq0$. The zeros of the two numerators coincide, since the vertical bracket term vanishes when the three cross products vanish. When $\cP=0$, the horizontal plane projects with rank one to each of the first two factors, with different kernels; \eqref{eq:horizontal} and the last cross product imply that a basis can be chosen as $(U,V,Z)=(n,0,0),(0,n,0)$, where $n$ is a unit vector perpendicular to both $p,q$. This is the zero-plane description of \cite[Lemma~3.2]{ottenburger-deformations}.

For fixed $r_0,t$, the set of horizontal pairs Euclidean orthonormal in $(U,V,Z)$ over the compact base is compact. Near a zero plane one can change basis by inverting the matrix of the two linear forms $\langle n,U\rangle,\langle n,V\rangle$. The new pair has the form
\begin{equation}\label{eq:graph}
 U_1=n+A_1,\quad V_1=B_1,\quad U_2=C_1,\quad V_2=n+D_1,
 \qquad A_1,B_1,C_1,D_1\perp n.
\end{equation}
For any sufficiently small $\eta>0$ a common threshold $\tau>0$ can be chosen so that all pairs with $\cP<\tau$ have such a basis with $1\leq |U_1|\leq2$ and $E=\mathcal R_0(w)<\eta$. Indeed otherwise compactness would give a limit pair at a zero plane for which this invertible change of basis is available on an open neighborhood. The threshold may depend on $r_0$.

In the graph basis, the three cross products in \eqref{eq:product}, projected to $n^\perp$, control $|C_1|$, $|B_1|$ and $t^2|C_1+D_1-A_1-B_1|$. Hence
\[
 E\geq\frac{\min(1,t^3)}{16}
 (|B_1|^2+|C_1|^2+|D_1-A_1|^2).
\]
Moreover \eqref{eq:horizontal} gives $|r_0^2Z_1|\leq2|B_1|/|b|$, $|r_0^2Z_2|\leq2|C_1|/|a|$. With $N=U_1/|U_1|$, the latitudes of $p,q$ with respect to the equator perpendicular to $N$ are $O(\sqrt E)$, by the remaining two equations of \eqref{eq:horizontal}. Reversing $n$ and both basis vectors if necessary, the equatorial projections can be placed in the oriented interval with separation in $[0,\pi]$ used in \eqref{eq:cylinder}. The longitude-latitude coordinate frame is uniformly nonsingular at small latitudes. Substitution of the projected velocities in this frame gives the center pair above on retaining only the terms with $|U_1|N$; all omitted terms are bounded by a fixed multiple of $|B_1|+|C_1|+|D_1-A_1|$. Thus the graph estimate of \cite[Lemma~8.3]{ottenburger-deformations} takes the form
\begin{equation}\label{eq:graphestimate}
 |w-w_0|^2\leq K E,
\end{equation}
where $K$ is independent of the fiber scale. This comparison does not require the entire set of zero planes in the Grassmannian to be a smooth submanifold.

\subsection{Choice of the parameters}
We record precisely the final implication of these estimates. The center basis has determinant $2c_Ld_L$ in the longitudinal coordinates. Its square is bounded above and away from zero. Accordingly the quadratic coefficient for the center numerator tends uniformly to $+\infty$ as $\epsilon$ tends to zero, by \eqref{eq:second}. Once $t,H,Q,C,K$ are fixed, choose $\epsilon$ so small that this coefficient is at least $KC^2+2$. Fix the corresponding $r_0$. On a common interval in $s$, $g_s$ is positive definite by compactness of $P$. The Taylor formula for the numerator reads
\[
 \mathcal R_s(w)=E+s\mathcal A(w)+s^2\mathcal B(s,w),
 \quad \mathcal A(w)=\partial_s\mathcal R_s(w)|_{s=0},
\]
Here $\mathcal B$ is the integral Taylor remainder and is continuous. Its center values satisfy $\mathcal B(0,w_0)\geq KC^2+2$. For fixed $\epsilon$, compactness gives a neighborhood of all centers and an interval in $s$ on which $\mathcal B(s,w)\geq KC^2+1$.

Choose $\eta$, and then $\tau$ as above, so that $D=\sqrt{KE}\leq1$ and the pairs in \eqref{eq:graphestimate} lie in that neighborhood. Decrease the interval in $s$ to ensure $|s|M_\epsilon\leq1/(2K)$. By \eqref{eq:firstvariation}, for the graph pairs we have
\begin{align*}
 \mathcal R_s(w)&\geq E-C|s|D-M_\epsilon|s|D^2+(KC^2+1)s^2\\
 &\geq\frac{D^2}{2K}-C|s|D+(KC^2+1)s^2\\
 &\geq \frac{D^2}{4K}+s^2>0\qquad(s\ne0).
\end{align*}
The last inequality follows by completing the square. A change of basis multiplies the curvature numerator by the square of the determinant and hence does not change its sign. For the complementary normalized pairs, with $\cP\geq\tau$, the background numerator is at least $\tau$. Uniform continuity on the compact family of normalized pairs gives positivity for all sufficiently small $|s|$. Every tangent plane has a horizontal lift in the product quotient and an orthonormal basis for the Euclidean norm in $(U,V,Z)$, which is positive definite on the lift space by \eqref{eq:horizontal}. It thus belongs to one of the two regions. The sectional denominator of a linearly independent pair is strictly positive.

This explains why the three geometric inputs --- the ambient realization with \eqref{eq:analytic-input}, the intrinsic leading estimate \eqref{eq:firstvariation} and the uniform graph estimate \eqref{eq:graphestimate} --- suffice for the strict positivity assertion of \cite[Theorem~8.4]{ottenburger-deformations}. The equivariance established here is compatible with each of these inputs. The same estimates are formulated for arbitrary $ab\ne0$ in \Opre; the constants may depend on $a,b$. The validity of the original analytic construction, including its transverse estimates, is not decided by the group-theoretic argument.

\section{The topology of the quotient manifolds}\label{sec:topology}

Let $\Lambda$ satisfy \eqref{eq:admissible}, and let $\widetilde\Lambda\subset\N$ be its full inverse image under $\N\to\Ne$. Thus $|\widetilde\Lambda|=em$. Write $a_0=a/r$, $b_0=b/r$ and $P_0=L^{a_0,b_0}$. We first identify the deck group, keeping track of the kernel of the lifted action.

\begin{proposition}\label{prop:deck}
With the above notation,
\begin{equation}\label{eq:deck}
 \Pi_\Lambda\cong(\mu_r\times\widetilde\Lambda)/J_e,
\end{equation}
where $J_1=\{1\}$ and, for $e=2$,
\[
 J_2=\big\langle\big((-1)^{a_0+b_0},-1\big)\big\rangle.
\]
In the latter expression $(-1)^{a_0+b_0}$ is an element of $\mu_r$. The action of $\Pi_\Lambda$ on $H_*(P_0;\Z)$ is trivial.
\end{proposition}
\begin{proof}
The map \eqref{eq:power-cover} commutes with the diagonal action. Let $(c,v)\in\mu_r\times\widetilde\Lambda$ act on $P_0$ by phase multiplication by $c$ followed by $\Phi_v$. If a point is fixed, its image in $P$ is fixed by the class of $v$ in $\Lambda$. Freeness implies $v\in K_e$. For $v=1$, the phase is free, so $c=1$. If $e=2$ and $v=-1$, its action on $P_0$ is multiplication of the phase by $(-1)^{a_0+b_0}$. Since $r(a_0+b_0)$ is even this sign lies in $\mu_r$. A fixed point is then possible precisely when $c=(-1)^{a_0+b_0}$; in that case the element acts identically on $P_0$. These are exactly the elements of $J_e$. The residual action is free, and its orbit space is $M_\Lambda$, as taking the quotient first by $\mu_r$ gives $P$. Since $P_0$ is simply connected by Lemma~\ref{lem:cover}, this is the universal covering. Each deck transformation is induced by an element of the connected group $S^1\times G$ acting on $P_0$. It is therefore isotopic to the identity, which proves the last assertion and orientability of the quotient.
\end{proof}

\begin{proof}[Proof of Theorem~\ref{thm:reduction}(1)]
The universal cover and the second homotopy group follow from Lemma~\ref{lem:cover} and Proposition~\ref{prop:deck}. We calculate the groups in \eqref{eq:deck}. If $e=1$, the deck group is $\mu_r\times\Lambda$, and $r$ divides both weights. Thus $\gcd(r,m)=1$. For cyclic $\Lambda$ the product is cyclic of order $rm$ by the Chinese remainder theorem. For $\Lambda\cong\Dic_n$ this gives the second case of \eqref{eq:pi1-main}.

Suppose $e=2$. If $a_0+b_0$ is even then $J_2$ is generated by $(1,-1)$. In this case $r$ divides both weights, so again $\gcd(r,m)=1$. The group in \eqref{eq:deck} is $\mu_r\times\Lambda$. As $a_0,b_0$ are relatively prime, their even sum means they are both odd; one of $(a_0+b_0)/2,(a_0-b_0)/2$ is even. By \eqref{eq:admissible}, $m$ must be odd and hence $\Lambda$ cyclic. This gives $\Cyc_{rm}$.

If $a_0+b_0$ is odd, $r$ is even. Put $R=r/2$, so that $w_\pm=R(a_0\pm b_0)$ and $\gcd(R,m)=1$. For a cyclic subgroup of $O(2)$ of order $m$, its full inverse image is cyclic of order $2m$ (this also holds for a reflection of order two). Writing $x$ for a generator of $\mu_r$ and $y$ for a generator of the inverse image, \eqref{eq:deck} has presentation
\[
 x^r=y^{2m}=1,\qquad y^m=x^R,\qquad xy=yx.
\]
This is an abelian group of order $rm$. In the additive presentation the gcd of the entries of the relation matrix is $\gcd(r,2m,m,R)=1$; the Smith normal form therefore has only one nontrivial invariant factor. Thus the group is cyclic of order $rm$.

For $\Lambda\cong\Dih_n$, both weights must be odd. Hence $R$ is odd and $\widetilde\Lambda\cong\Dic_n$, by Lemma~\ref{lem:kernel}. The factor $\mu_r\cong\mu_R\times\mu_2$ splits, and $J_2$ identifies the order-two factor with $\{1,-1\}$ in $\Dic_n$. Explicitly $(c,\eta,v)\mapsto(c,\eta v)$ induces an isomorphism onto $\mu_R\times\Dic_n$. This gives the last case in \eqref{eq:pi1-main}. In both noncyclic cases the cyclic factor has odd order and is relatively prime to $4n$ by \eqref{eq:admissible}.
\end{proof}

\begin{lemma}\label{lem:group-homology}
For every finite subgroup $F$ of $G$ one has $H_2(F;\Z)=0$. For every group $\Pi_\Lambda$ in \eqref{eq:pi1-main} one has $H_2(\Pi_\Lambda;\Z)=0$.
\end{lemma}
\begin{proof}
For $F$, use the free left action on $S^3=G$. In the Cartan--Leray spectral sequence \cite[Chapter~IX]{brown}, only the row $q=0$ contributes in total degree two, and no differential meets $E^2_{2,0}$. Thus $H_2(F;\Z)\cong H_2(S^3/F;\Z)=0$, the last equality by Poincar\'e duality since $H^1(S^3/F;\Z)=0$. This also proves the vanishing for cyclic groups. For the direct products in \eqref{eq:pi1-main}, the K\"unneth formula for group homology in degree two leaves only the tensor product of the degree-one groups, in addition to the two degree-two groups. That tensor product vanishes since the factor orders are relatively prime. This proves the claim.
\end{proof}

\begin{proof}[Proof of Theorem~\ref{thm:reduction}(2)]
For the action of $\Pi_\Lambda$ on $P_0$ use the Cartan--Leray spectral sequence
\[
 E^2_{p,q}=H_p(\Pi_\Lambda;H_q(P_0;\Z))\Longrightarrow H_{p+q}(M_\Lambda;\Z).
\]
The coefficient action is trivial by Proposition~\ref{prop:deck}. In total degree two, $E^2_{0,2}\cong\Z$, $E^2_{1,1}=0$ and $E^2_{2,0}=0$, the last by Lemma~\ref{lem:group-homology}. The only possible nonzero differential entering $E^j_{0,2}$ comes from $E^3_{3,0}$, a subquotient of the finite group $H_3(\Pi_\Lambda;\Z)$. It vanishes because its target is torsion-free; thus $H_2(M_\Lambda;\Z)\cong\Z$. The degree-one Hurewicz map identifies $H_1(M_\Lambda;\Z)$ with $(\Pi_\Lambda)_{\mathrm{ab}}$, not in general the full fundamental group. The universal coefficient theorem and Poincar\'e duality give $H_3(M_\Lambda;\Z)\cong H^2(M_\Lambda;\Z)\cong\Z\oplus A_\Lambda$ (as abstract groups) and $H_4(M_\Lambda;\Z)=0$. The degree-zero and degree-five groups are $\Z$ by connectedness and orientability. Lemma~\ref{lem:group} gives the stated abelianizations in the dihedral cases. This proves \eqref{eq:homology-main}.
\end{proof}

For instance, on taking $n=2^k$ in Corollary~\ref{cor:family}, the first homology group is $\Cyc_R\oplus(\Z/2)^2$, independent of $k$, and the third is its direct sum with $\Z$. The order of the fundamental group is $4Rn$, so the manifolds are pairwise non-homotopy equivalent. The center of $\Cyc_R\times\Dic_n$ is $\Cyc_R\times\{1,-1\}$, giving \eqref{eq:family-main}. For example, the bundle $L^{3,6}$ has $r=3$, $e=1$, and the bundle $L^{6,12}$ has $r=6$, $e=2$. Both give the deck groups $\Cyc_3\times\Dic_{2^k}$, by different free actions on their total spaces. We do not assert that the quotients arising from different Chern pairs are distinct up to diffeomorphism, or that their cohomology rings are independent of $k$.

\section{The quotient metrics and the collapse}\label{sec:collapse}

Suppose that $g$ is an $\N$-invariant metric of strictly positive sectional curvature on $P$. Under the intrinsic positivity assertion of \cite[Theorem~8.4]{ottenburger-deformations}, one may take one fixed $g_s$ in \eqref{eq:deform}. Put
\[
 m_g=\min_{\operatorname{Gr}_2(TP)}\secg_g,\qquad
 b_g=\max_{\operatorname{Gr}_2(TP)}\secg_g.
\]
The Grassmann bundle of two-planes is compact and sectional curvature is continuous on it. Thus $0<m_g\leq b_g<\infty$. Replace $g$ by $\bar g=b_gg$, and put $\delta_{a,b}=m_g/b_g$. Since the action of every $\Lambda$ satisfying \eqref{eq:admissible} is free and isometric, the quotient has the unique smooth metric for which $P\to M_\Lambda$ is a local isometry. Sectional curvature is preserved by this map. Therefore \eqref{eq:pinched-main} holds with the same $\delta_{a,b}$ for every such subgroup. The metric and its rescaling are chosen before the finite subgroup. This proves Theorem~\ref{thm:reduction}(3). In particular no uniform pinching as $a,b$ vary is claimed.

For the family in Corollary~\ref{cor:family}, the effective group has order $4n/e$. Thus the quotient volume is $e\vol(P,\bar g)/(4n)$. Let $V_j$ generate the $T_j$-action with parameter $\vartheta$. Set $C=\max_P|V_j|_{\bar g}$. Each element of $\N$ differs on the right from an element of $\Gamma_n$ by a rotation of quaternion angle at most $\pi/(2n)$: in each component the quaternion angles are spaced by $\pi/n$. The same estimate works for the effective quotient, as the orbit distances do not depend on the choice of lift. The distances between the orbits of two points $x,y\in P$ thus satisfy
\[
 d_{P/\N}([x],[y])\leq d_{M_n}([x],[y])\leq
 d_{P/\N}([x],[y])+C\pi/(2n).
\]
The second inequality follows by approximating an element minimizing $d_{\bar g}(x,vy)$ over $v\in\N$. The graph of the natural surjection $M_n\to P/\N$ is a correspondence of distortion at most $C\pi/(2n)$. The correspondence characterization of Gromov--Hausdorff distance \cite{burago-burago-ivanov} gives
\begin{equation}\label{eq:gh}
 \dGH((M_n,g_n),P/\N)\leq\frac{C\pi}{4n}.
\end{equation}
The principal orbits have dimension one; the quotient has dimension four. This completes the metric assertion of Corollary~\ref{cor:family}. Since none of these manifolds has trivial second homotopy group, none is homeomorphic to a spherical space form. Taking $n=2^k$ gives arbitrarily large center indices with one pinching constant, proving Corollary~\ref{cor:conditional} under its stated hypothesis.

\begin{remark}
The collapse differs from the varying-Chern-class construction of \Opre. In that construction the limit is a product of round two-spheres and there is no common strictly positive lower curvature bound. Here the collapse is entirely due to finite quotients of one metric on a fixed bundle. The manifolds within each dihedral family do not have a common homotopy type.
\end{remark}

\section{Holonomy and the centrality of the orbit class}\label{sec:holonomy}

Consider a fixed bundle with odd weights $w_+,w_-$ and an admissible $n\geq2$. With the notation of Corollary~\ref{cor:family}, the universal cover $P_0$ has a deck group $\Pi_n=\Cyc_R\times\Dic_n$, where $R=r/e$ is odd and relatively prime to $4n$. The identifications in Section~\ref{sec:topology} realize this product by phase multiplication by $\mu_R$ and the diagonal action of $\Gamma_n$ on $P_0$. Indeed, for $e=1$ this is the original product action; for $e=2$ it follows by restricting the representatives in \eqref{eq:deck} to $\mu_R\times\widetilde\Lambda$. Both cases have primitive Chern coefficients $a_0,b_0$ of different parity. In particular $\Phi_{-1}$ on $P_0$ is phase multiplication by $-1$.

The circle $T_j$ on $P_0$ is normalized by $\Pi_n$. The resulting homomorphism to $\operatorname{Aut}(T_j)\cong\{1,-1\}$ is
\[
 \rho(c,A)=1,\qquad \rho(c,B)=-1 \qquad(c\in\mu_R),
\]
where $A,B$ are the generators of \eqref{eq:dic}. Its kernel $H_n=\mu_R\times\langle A\rangle$ is cyclic of order $2Rn$, and the corresponding double covering $\widehat M_n=P_0/H_n$ carries a global circle action. The action on $M_n$ is in general only local, as the remaining deck transformation reverses the circle direction. These actions are isometric if the metric hypothesis holds, using the pullback of the metric on $P$.

\begin{proposition}\label{prop:holonomy}
In the above family the following assertions hold.
\begin{enumerate}
\item The effective circle action on $\widehat M_n$ has stabilizers of order at most $\max(|w_+|,|w_-|)$, independently of $n$.
\item The principal orbit class in $\Pi_n$, up to orientation and conjugation, is $A$ in the second direct factor. It generates a subgroup of order $2n$ central in $H_n$, but not in $\Pi_n$.
\item No element of $\Pi_n\setminus H_n$ preserves an individual $T_j$-orbit on $P_0$.
\end{enumerate}
\end{proposition}
\begin{proof}
On $P$ let $T_{\rm eff}=T_j/K_e$ and $C_{\rm eff}$ be the image of $\langle A\rangle$. Then $\widehat M_n=P/C_{\rm eff}$ by the description of the deck group. The action of $T_{\rm eff}/C_{\rm eff}$ on this quotient is effective because $T_{\rm eff}$ has trivial principal stabilizer. Its stabilizer at the image of $x$ is $(T_{{\rm eff},x} C_{\rm eff})/C_{\rm eff}\cong T_{{\rm eff},x}$, since $C_{\rm eff}$ acts freely. Equation \eqref{eq:pole} gives (1).

On $P_0$, every element of $\Pi_n\setminus H_n$ acts as phase multiplication by $c\in\mu_R$ followed by a left multiplication from $iT_j$. If such an element preserves an individual $T_j$-orbit, composing with a suitable rotation gives a fixed point of an element of the same form. Its square is phase multiplication by $-c^2$, which is not the identity since $R$ is odd. A nonidentity phase has no fixed points. This proves (3).

Choose a point in $P_0$ over two base points not both poles of $T_j$. An element $(c,A^j)$ of $H_n$ preserves its $T_j$-orbit only if the phase $c$ can be realized there by a circle rotation. Such a rotation must preserve the base point, so is $1$ or $-1$. Their phase multipliers are $1$ and $-1$, respectively, on $P_0$. Since $R$ is odd, this forces $c=1$. Thus the subgroup of the deck group preserving this orbit is exactly $\langle A\rangle$, and it acts freely on the circle. Traversing the image of the principal orbit lifts to $J(\vartheta)x$, $0\leq\vartheta\leq\pi/n$, with endpoint $Ax$. This proves (2), using \eqref{eq:dic} for noncentrality.
\end{proof}

The group $H_n$ is a maximal normal cyclic subgroup of $\Pi_n$: any element outside it conjugates $A$ to its inverse and does not commute with $A$. The preceding calculation gives
\begin{equation}\label{eq:indices}
 [H_n:\langle A\rangle]=R,\qquad
 [H_n:H_n\cap Z(\Pi_n)]=n.
\end{equation}
In particular the first index remains fixed while the second grows. For $L^{1,2}$ we recover $R=1$ and the isotropy bound three. The same phenomenon occurs for $L^{2,4}$ with the effective ordinary dihedral group; its fundamental group is again $\Dic_n$.

In the published proof of Theorem A of Fang and Rong \cite[pp.~838--840]{fang-rong}, the rank-one case of the local torus action is treated using a maximal normal cyclic subgroup of the fundamental group. A growing index of the center is used to infer growing orbit isotropy. At this point the principal orbit class is taken to be central in the full fundamental group. For a normalized circle action with nontrivial holonomy, this does not follow from the group relations: conjugation can send the orbit generator to its inverse. In the present model the principal orbit class is central in the holonomy kernel, but \eqref{eq:indices} does not give the requisite lower bound for its index from the center index. Meanwhile (1) supplies a uniform upper bound for the isotropy orders.

This calculation concerns a particular implication in the proof. It does not exclude a further geometric argument establishing the spherical space form conclusion. Without the positive curvature assumption the quotients here are not counterexamples to \cite[Theorem~A]{fang-rong}. The question raised by Corollary~\ref{cor:conditional} is whether the explicit deformations yield positive curvature while retaining precisely this normalizer action.

\section{Concluding remarks}\label{sec:outlook}

The criterion for freeness in Section~\ref{sec:action} applies to the diagonal action of every finite subgroup of $G/K_e$, not only to subgroups of the normalizer. The latter restriction comes from the harmonic lifts used in the deformation, which preserve the unoriented line $\R j$. Thus the cyclic and dihedral actions arising from this effective normalizer are covered by the preceding results. The binary tetrahedral, octahedral and icosahedral subgroups (or their effective images) do not lie in the normalizer. The freeness criterion is already available for them, but the construction here does not establish invariance of the deformation tensors under these groups. It would be interesting to determine whether the boundary data and their interpolation can be chosen to retain these additional symmetries. Averaging the metric itself is not a positivity argument.

A further question concerns a general formulation of the geometric deformation method, beyond these circle bundles and in higher dimensions. In particular one may ask under which geometric and analytic conditions the description of the zero-curvature planes, the construction and global realization of the deformation tensors, and the estimates for the curvature variation can be obtained while preserving prescribed symmetries. Such a formulation may be useful for other existence and rigidity questions in positive sectional curvature.

\section*{Supplementary verification}

Selected algebraic and analytic arguments have been checked in Lean 4 \cite{lean4,mathlib}. The supplementary development extends the earlier V33 coordinate model and the V34d/V35d equivariance and quotient arguments to general integer Chern coefficients. The V37 development includes the algebraic quotient relation, the freeness criterion under the torus-spectrum hypothesis, the power map on the phase, the free lifted product action, the arithmetic conditions for the effective action and the center-index calculation. The integrated declarations \texttt{v37\_integrated\_general} and \texttt{v37\_integrated\_all\_quotients} were checked with the standard axioms of Lean. The V37 protocol reports 36 successful axiom queries in three modules, no errors and no \texttt{sorryAx} dependency among the queried declarations.

These declarations retain hypotheses linking the explicit coordinate model, the actual tensor evaluations, the intrinsic curvature and quotient topology. The effective-group central quotient calculation and the integral homology calculations above are classical arguments. The formal checks supplement the classical proof; they do not supply an intrinsic formal proof of the positivity input or of Corollary~\ref{cor:conditional}.

\section*{Use of AI tools}

The present work grew out of my earlier research on the topology and geometry of principal circle bundles and my study of the equivariant properties of the geometric deformation method developed in my preceding work. My contributions include the mathematical conception, the choice of geometric and topological constructions, and the analysis of their implications for existing rigidity results. ChatGPT assisted in developing and checking mathematical arguments (Sections~\ref{sec:action}--\ref{sec:holonomy}), preparing the Lean development and refining the manuscript. I take full responsibility for the mathematical content and the accuracy of the references.

\bibliographystyle{amsplain}
\bibliography{references}
\end{document}